\documentclass[11pt,reqno]{amsart}
\usepackage{amsmath,amssymb,amsthm}
\usepackage{tikz}
\usepackage{needspace}
\usepackage{float}
\usepackage[hidelinks]{hyperref}
\newtheorem{theorem}{Theorem}
\newcommand{\F}{\mathbb F}
\newcommand{\Z}{\mathbb Z}
\newcommand{\C}{\mathbb C}
\newcommand{\SL}{\operatorname{SL}}
\title[A finitely generated inner amenable group]{A Finitely Generated Inner Amenable Group Whose von Neumann Algebra Does Not Have Property Gamma}
\author{Han Li}
\address{Department of Mathematics and Computer Science, Wesleyan University, Science Tower 655, 265 Church Street, Middletown, CT 06459-0128, USA}
\email{hli03@wesleyan.edu}
\hypersetup{pdftitle={A Finitely Generated Inner Amenable Group Whose von Neumann Algebra Does Not Have Property Gamma},pdfauthor={Han Li}}
\begin{document}
\raggedbottom
\begin{abstract}
We construct a finitely generated ICC inner amenable group whose group von Neumann algebra does not have property Gamma, confirming an expectation of Vaes. The construction replaces the arithmetic in Vaes' example by modules over $\F_2[t]$ and uses a single additive shift to achieve finite generation while preserving inner amenability. Property (T) and Vaes' large-atom argument rule out property Gamma. We also show that the group admits a free ergodic stable probability-measure-preserving action, preserving a further feature of Vaes' original example established by Kida.
\end{abstract}
\maketitle
\section{Introduction}\label{subsec:inner-amenability}
Recall that a countably infinite group $G$ is ICC if every nonidentity conjugacy class is infinite. An ICC group $G$ is inner amenable if there is a conjugation-invariant mean on $G\setminus\{e\}$; such a mean necessarily vanishes on finite subsets. In 1975, Effros \cite{Effros} showed that a countably infinite ICC group is inner amenable whenever its group von Neumann algebra has property Gamma. Vaes \cite{Vaes}, inspired by Schmidt \cite[Example 2.7]{Schmidt}, disproved the converse in 2012 and expressed his strong belief that finitely generated examples exist \cite[Section 4, p.~393]{Vaes}.

For a countably infinite ICC group $G$, the group von Neumann algebra $L(G)$ is a $\mathrm{II}_1$ factor with canonical trace $\tau$, and we write $\|x\|_2=\tau(x^*x)^{1/2}$. It has property Gamma if there are trace-zero unitaries $w_m\in L(G)$ with $\|[w_m,x]\|_2\to0$ for every $x\in L(G)$. For a $\mathrm{II}_1$ factor with separable predual, the absence of property Gamma is equivalent to fullness \cite[Corollary 3.8]{Connes}.
The finite-generation problem was revisited in \cite[Question 6.3]{BZ} and \cite[Section 2.3]{Bash}. We address the original existence problem, without claiming finite presentability, type $F_\infty$, or a cloning-system construction as in the stronger questions of \cite{BZ}.

\begin{theorem}\label{thm:main}
There exists a finitely generated inner amenable ICC group $G$ such that $L(G)$ does not have property Gamma.
\end{theorem}

Our construction is a finitely generated refinement of Vaes' original construction. In his example, $\SL_3(\Z)$ acts diagonally on the sum of modules $(\Z/p_i\Z)^3$ for distinct primes $p_i$. The Chinese remainder theorem ensures independence of the quotient actions, but the different orders of nonzero vectors prevent an additive automorphism from connecting the modules. Replacing $\Z$ by $\F_2[t]$ retains independence and removes this obstruction.

We let $\Lambda=\SL_3(\F_2[t])$ act on the direct sum $V$ of modules $(\F_2[t]/(P_i))^3$ for distinct monic irreducibles $P_i$, indexed by $\Z$. All modules have characteristic two. A single additive shift connects their bases; together with transitivity on nonzero vectors in each module, it lets the orbit of one basis vector span $V$. This gives a finitely generated semidirect product $V\rtimes(\Lambda*\Z)$, replacing the successive amalgamated free products in Vaes' construction.

To obtain inner amenability, we arrange the modules in increasingly long packets of equal dimension. The union of the nonzero vectors in a packet is invariant under $\Lambda$ and almost invariant under the shift, since all but the terminal module are carried onto their successors. Independence of the quotient actions and Vaes' large-atom mechanism \cite[Lemma 3 and pp.~392--393]{Vaes}, together with property (T) of $\Lambda$, rule out property Gamma.

Kida's generalization of Vaes' construction \cite[Section 6]{KidaVaes} cannot yield a finitely generated ICC group (see Section~\ref{sec:group}). His HNN extensions of property (T) groups do yield finitely generated ICC inner amenable groups \cite[Theorem 1.1]{Kida}, but their group von Neumann algebras have property Gamma by Ozawa's theorem \cite[Theorem 1.4]{Kida}.

Related work of Bashwinger and DeBonis \cite{BD} uses shifts in the setting of shift-similar and Houghton-like groups. In the proof of their Theorem 4.1, normalized sums of transpositions associated with F\o lner sets give almost invariant $L^2$-unit vectors. Exponentiation and a nontriviality estimate (their Lemma 4.5) yield nontrivial bounded central sequences and hence property Gamma. In contrast, our additive shift produces almost invariant $L^2$-unit vectors, while the large-atom argument rules out property Gamma.

We next turn to another aspect of Vaes' construction, namely the existence of stable actions. Recall that a free ergodic probability-measure-preserving (pmp) action is stable if its orbit equivalence relation is isomorphic to its product with the ergodic hyperfinite equivalence relation of type $\mathrm{II}_1$. Here and below, freeness is understood in the almost-everywhere sense. A countable group is called stable if it admits such an action.

Kida \cite[Section 6]{KidaVaes} showed that Vaes' original group is stable. It is therefore natural to ask whether our finite-generation modification of Vaes' construction preserves stability. The following theorem answers this question affirmatively.

\begin{theorem}\label{thm:stable}
The group $G$ constructed in the proof of Theorem~\ref{thm:main} admits a free ergodic stable probability-measure-preserving action.
\end{theorem}

Thus Vaes' finite-generation problem has a positive answer even within the class of stable groups. Since a free ergodic stable pmp action yields a McDuff group-measure space factor \cite[Section 1]{DV}, our finitely generated ICC group has a full group factor but admits a McDuff crossed product. Without finite generation, this phenomenon was already known by Vaes \cite{Vaes} and Kida \cite{KidaVaes}; see also \cite[Figure 1]{DV}. By contrast, Kida's HNN examples \cite{Kida} admit no stable action and, by Deprez and Vaes \cite[Theorem 2.1]{DV}, no McDuff crossed product of a free ergodic pmp action.

Our proof of stability is related to Kida's proof for Vaes groups \cite[Theorem 6.1]{KidaVaes}, in which auxiliary probability-space coordinates are used to select translations equivariantly in distant finite modules. In our construction, however, the additive shift moves these modules, so the eventual exact commutation with each fixed group element used in Kida's proof is no longer available. We overcome this difficulty by introducing cyclic transport of index--vector--covector triples within the same increasingly long packets used to establish inner amenability, thereby obtaining a stability sequence.

\noindent\textbf{Organization of the paper.} Section~\ref{sec:group} constructs $G$, establishes finite generation, compares it with the Vaes--Kida groups, and discusses finite presentability. Section~\ref{sec:proof} completes the proof of Theorem~\ref{thm:main}. Section~\ref{sec:stability} proves Theorem~\ref{thm:stable}.

\medskip
\noindent\textbf{Acknowledgment.} The author thanks Chi-Keung Ng for his collaboration on group actions on von Neumann algebras during 2012–2013. It was through this collaboration that the author first learned of Vaes' problem. This work was partially supported by the Simons Foundation through a Collaboration Grant for Mathematicians (\#853671).

\medskip
\noindent\textbf{AI Declaration.} The author used OpenAI's ChatGPT (GPT-6) to explore proof strategies, investigate examples and counterexamples, search the mathematical literature, and revise the exposition and LaTeX manuscript. The author has independently verified all mathematical arguments and takes full responsibility for the contents of the paper.

\section{Construction of the group}\label{sec:group}
Put $R=\F_2[t]$ and $\Lambda=\SL_3(R)$. The group $\Lambda$ is a lattice in $\SL_3(\F_2((t^{-1})))$ and has property (T) by Kazhdan's theorem; see \cite[Example 3.4.1]{BHV} for both assertions. In particular, $\Lambda$ is finitely generated.

Partition $\Z$ into consecutive finite intervals $I_m$, $m\in\Z$, of lengths $\ell_m=|m|+1$, ordered by $m$. Choose pairwise distinct monic irreducibles $P_i\in R$, $i\in\Z$, whose degrees $n_i$ are constant on each $I_m$, tend to infinity as $|i|\to\infty$, and satisfy
\begin{equation}\label{eq:small}
\sum_{i\in\Z}2^{-3n_i}<\tfrac12.
\end{equation}
Such a choice is possible since, by Gauss' formula (see \cite[Chapter 3]{LidlNiederreiter}), the number of monic irreducible polynomials of degree $d$ over $\F_2$ is asymptotic to $2^d/d$ as $d\to\infty$: choose distinct sufficiently large degrees for the intervals, with their contributions to \eqref{eq:small} summable and of total less than $1/2$.
Let
\[
 V_i=(R/(P_i))^3,\qquad V=\bigoplus_{i\in\Z}V_i,
\]
as additive groups. We identify each $V_i$ with its canonical image in $V$. Since $P_i$ is irreducible of degree $n_i$, the quotient $R/(P_i)$ is a field of cardinality $2^{n_i}$. Thus
\begin{equation}\label{eq:module-size}
 \dim_{\F_2}V_i=3n_i,\qquad |V_i|=2^{3n_i}.
\end{equation}
Equip $V$ with the diagonal reduction action of $\Lambda$. Two elementary properties of this action will be used. First, for every finite $J\subset\Z$, the reduction map
\[
 \Lambda\longrightarrow\prod_{i\in J}\SL_3(R/(P_i))
\]
is surjective: the Chinese remainder theorem lifts each elementary matrix in a single coordinate (with identity in the other coordinates) to an elementary matrix over $R$, and these matrices generate the product. Second, $\SL_3(R/(P_i))$ acts transitively on $V_i\setminus\{0\}$. Indeed, extend two nonzero vectors to bases and adjust the determinant of a map between the bases by rescaling the image of another basis vector. Together these facts allow the actions on any finite collection of nonzero coordinates to be prescribed independently.

To extend the action of $\Lambda$ on $V$ to the free product $\Lambda*\Z$, it suffices to specify an additive automorphism $T$ of $V$. Since the $V_i$ are vector spaces over the common field $\F_2$, we construct $T$ by permuting an $\F_2$-basis of $V$.

\begin{figure}[H]
\centering
\begin{tikzpicture}[x=0.76cm,y=0.16cm,>=stealth, every node/.style={font=\scriptsize}]
  \foreach \i/\n in {0/12,1/12,2/9,3/9,4/3,5/15,6/15,7/18,8/18} {
    \foreach \j in {1,...,\n} {\fill (\i,\j) circle (1.05pt);}
  }
  \foreach \i in {0,...,7} {\draw[->,thick] (\i+0.12,1)--(\i+0.88,1);}
  \draw[->,thick] (1.12,10)--(4.88,10);
  \node[above] at (3,10) {$T$};
  \draw[<->,dashed,thick] (7.25,2)--(7.25,17.8) node[above] {$\Lambda$};
  \draw (4,1) circle (2.8pt);
  \node[below] at (4,0.45) {$b_{0,1}$};
  \node[left] at (-0.14,1) {$1$};
  \node[left] at (-0.14,10) {$j$};
  \node[left] at (-0.26,6) {$\cdots$};
  \node[right] at (8.26,6) {$\cdots$};
  \node[right] at (8.15,1) {$T$};
  \foreach \i/\lab in {0/-4,1/-3,2/-2,3/-1,4/0,5/1,6/2,7/3,8/4} {\node[below] at (\i,-2.5) {$\lab$};}
  \node[left] at (-0.15,-2.5) {$i$};
\end{tikzpicture}
\caption{Basis array with illustrative degrees. Column $i$ has $3n_i$ dots, one for each basis vector. The shift $T$ moves each dot to the next available dot on its row. The dashed arrow denotes transitivity of $\Lambda$ on nonzero vectors in a module, not a permutation of its basis.}
\label{fig:shift}
\end{figure}
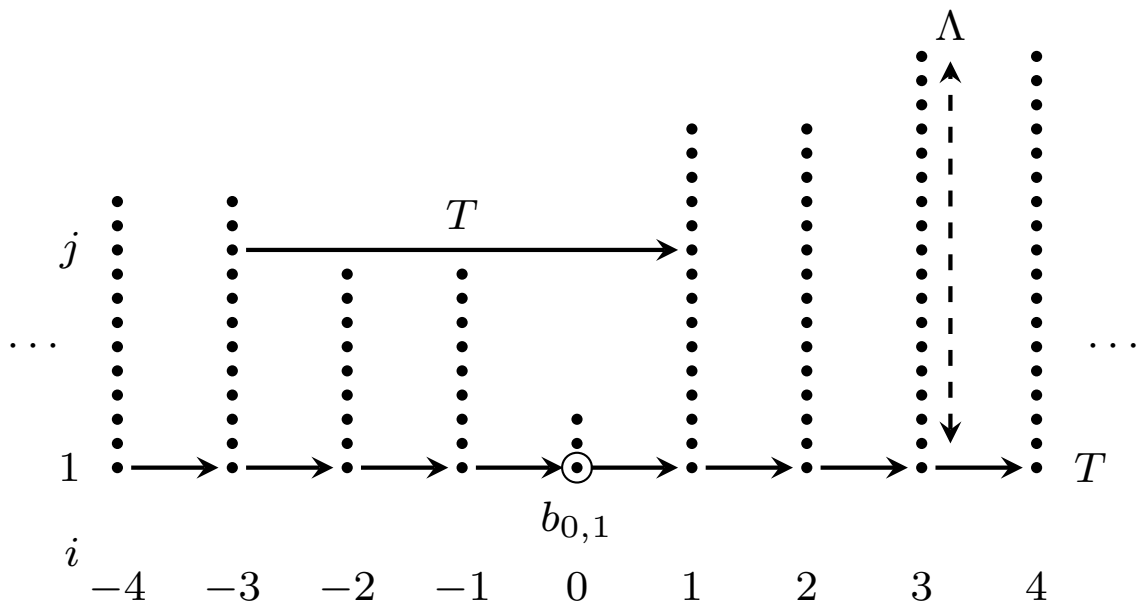

\Needspace{18\baselineskip}
By \eqref{eq:module-size}, we may fix an $\F_2$-basis $b_{i,1},\ldots,b_{i,3n_i}$ of each $V_i$. We visualize the resulting basis of $V$ as an array of dots, with the basis of each $V_i$ forming a column (Figure~\ref{fig:shift}). Define $T$ on the basis by
\[
 T(b_{i,j})=b_{\ell,j},\qquad
 \ell=\min\{k>i:\dim_{\F_2}V_k=3n_k\geq j\}.
\]

The shift $T$ moves each basis vector horizontally to the next available position in its row. Since $3n_i\to\infty$ as $|i|\to\infty$, every row extends infinitely in both directions. Thus $T$ permutes the basis and extends to an automorphism of $V$. Every basis orbit is infinite, so no nonempty finite basis support is invariant under a nonzero power of $T$. In particular, every nonzero vector has an infinite $T$-orbit. Also, $T(b_{i,1})=b_{i+1,1}$ and $T(V_i)=V_{i+1}$ whenever $i,i+1$ lie in the same interval.

Extend the action of $\Lambda$ on $V$ to the free product $B=\Lambda*\langle s\rangle$, where $\langle s\rangle\cong\Z$, by letting $s$ act as $T$. Define
\begin{equation}\label{eq:group}
 G=V\rtimes B.
\end{equation}
Identify $B$ with its canonical subgroup of $G$. We use $\cdot$ for actions and juxtaposition for group multiplication, so $bvb^{-1}=b\cdot v$ ($b\in B$, $v\in V$).

\noindent\textbf{Finite generation.}
Combining horizontal motion and vertical transitivity (Figure~\ref{fig:shift}), the subgroup generated by a finite generating set of $\Lambda$, together with $s$ and $b_{0,1}$ contains $B$ and all $b_{i,1}=s^i\cdot b_{0,1}=T^i(b_{0,1})$. By transitivity of $\Lambda$ on $V_i\setminus\{0\}$, we reach every nonzero vector in each column. Thus the $B$-orbit of $b_{0,1}$ spans $V$, and the indicated finite set generates $G$.

\medskip\noindent\textbf{Comparison with the Vaes--Kida construction.}
Kida \cite[Section 6]{KidaVaes} allows arbitrary nontrivial finite groups $H_n$ in place of Vaes' modules and successive amalgamations with $K_N\times E_N$ over $K_N$, where $K_N=\bigoplus_{n\geq N}H_n$. If the resulting increasing union were finitely generated, it would coincide with a finite stage. The normal form theorem for amalgamated free products then forces all subsequent $E_N$ to be trivial. For sufficiently large $n$, the finite group $H_n$ is normal, since it is normalized by the initial direct sum and the diagonal action and centralized by the finitely many additional groups. This contradicts ICC. Our shift avoids this obstruction by moving the modules rather than centralizing distant ones.

\medskip\noindent\textbf{Finite presentability.}
The construction above and the proof of Theorem~\ref{thm:main} below work with $\Lambda=\SL_d(\F_2[t])$ and $V_i=(R/(P_i))^d$ for every $d\geq3$, replacing $3n_i$ by $dn_i$ throughout. Although $\Lambda$ is finitely presented for $d\geq4$ by a theorem of Rehmann and Soul\'e \cite{RehmannSoule}, the resulting group $G$ is never finitely presented. Indeed, the freedom to modify individual coordinate actions gives the following obstruction.

If $G$ were finitely presented, it would admit a finite presentation on the finite generating set used above. Evaluate its finitely many relators from right to left, using the normal form $(v,b)\in V\rtimes B$. Only finitely many coordinate indices occur in the supports of the intermediate vectors $v$. Choose an index $i$ outside this finite set in a packet of length at least two, and choose $Q=P_j$ for a different index $j$ in the same packet. Replace the reduction action of $\Lambda$ on $V_i$ by its action on $(R/(Q))^d$, using an additive isomorphism to identify the underlying vector spaces. Keep all other actions and the shift $T$ unchanged. This defines another semidirect product $G'$ by the universal property of $B$. Each relator still evaluates to the identity in $G'$, because at every step its vector component is unchanged.

In $G$ every elementary matrix $I_d+P_i E_{ab}$ ($a\ne b$) fixes $b_{i,1}=s^ib_{0,1}s^{-i}$ under conjugation. In $G'$, the image of $P_i$ modulo $Q$ is nonzero, and some such elementary matrix moves this nonzero vector (choose $b$ where its $b$-th coordinate is nonzero and $a\ne b$). Thus a relation in the original generators fails in $G'$, contradicting the assumed presentation. Increasing the rank alone therefore cannot yield a finitely presented example of the kind sought in \cite[Question 6.3]{BZ}.

\section{Proof of the main theorem}\label{sec:proof}
\noindent\textbf{Inner amenability.}
To establish inner amenability, it suffices to exhibit nonempty finite sets $F_m\subseteq G\setminus\{e\}$ such that
\begin{equation}\label{eq:folner}
 \frac{|gF_mg^{-1}\mathbin{\triangle}F_m|}{|F_m|}\longrightarrow0\qquad(g\in G).
\end{equation}
Indeed, any weak-$*$ accumulation point of the uniform probability measures on $F_m$, viewed as states on $\ell^\infty(G\setminus\{e\})$, is a conjugation-invariant mean.

Recall that $I_m$ is a packet of $\ell_m=|I_m|=|m|+1$ consecutive indices on which the degrees $n_i$ are constant. In particular, $\ell_m\to\infty$ as $|m|\to\infty$. Let $F_m=\bigcup_{i\in I_m}(V_i\setminus\{0\})$, where zero is excluded because it is the identity of $G$. By \eqref{eq:module-size}, this is a disjoint union of $\ell_m$ sets of equal cardinality. It is invariant under conjugation by $V$ and $\Lambda$. The shift $T$ carries each nonterminal module onto its successor and sends every basis vector of the terminal module to a column strictly to the right of $I_m$. Hence
\[
 \frac{|T(F_m)\mathbin{\triangle} F_m|}{|F_m|}\leq\frac{2}{\ell_m}\longrightarrow0\quad(m\to+\infty).
\]
Since $|T^{-1}(F_m)\triangle F_m|=|T(F_m)\triangle F_m|$, the F\o lner condition \eqref{eq:folner} holds for the generators and their inverses, and hence for every $g\in G$ by the triangle inequality for symmetric differences. This gives inner amenability once the ICC property is verified below.

\medskip\noindent\textbf{ICC.}
We first show that $\Lambda$ is ICC. Suppose $g\in\Lambda$ has a finite conjugacy class. By the orbit-stabilizer formula for the conjugation action, its centralizer $C_\Lambda(g)$ has finite index in $\Lambda$. For each $i\ne j$, the subgroup
\[
 U_{ij}=\{I_3+rE_{ij}:r\in R\}\cong(R,+)
\]
is infinite, and $[U_{ij}:U_{ij}\cap C_\Lambda(g)]\leq[\Lambda:C_\Lambda(g)]<\infty$. Thus $U_{ij}\cap C_\Lambda(g)$ contains some $I_3+rE_{ij}$ with $r\ne0$. Expanding the commutation relation gives $r(gE_{ij}-E_{ij}g)=0$. Since $R$ is an integral domain, $g$ commutes with $E_{ij}$. This holds for every $i\ne j$, so $g$ is scalar. As $g$ is invertible and $R^\times=\{1\}$, we have $g=I_3$.

Every nonidentity element $h$ of $B=\Lambda*\langle s\rangle$ has an infinite $\Lambda$-conjugacy orbit: this follows from the ICC property of $\Lambda$ when $h\in\Lambda$, and from malnormality of the free factor $\Lambda$ when $h\notin\Lambda$, since then
\[
 C_\Lambda(h)\subseteq\Lambda\cap h\Lambda h^{-1}=\{e\}.
\]
The quotient map $G\to B$ sends the $\Lambda$-conjugacy orbit of any $g\in G\setminus V$ onto that of its nonidentity image. Thus this orbit is infinite. Finally, by the definition of the semidirect product, $svs^{-1}=s\cdot v=T(v)$ for every $v\in V$. Thus the conjugacy class of every nonzero $v\in V$ contains its infinite $T$-orbit. Hence $G$ is ICC.

\medskip\noindent\textbf{Absence of property Gamma.}
Let $M=L(G)$ with its canonical trace $\tau$ and put $\mathcal H=L^2(M,\tau)$. We identify $M$ with its canonical image in $\mathcal H$. Following Vaes \cite[Lemma 3 and pp.~392--393]{Vaes}, we consider the relative commutant $N=L(\Lambda)'\cap M$. Write $\pi(g)\xi=u_g\xi u_g^*$ for the conjugation representation of $\Lambda$ on $\mathcal H$.

The group unitaries $u_g$ form an orthonormal basis of $L^2(M)$ under the canonical identification with $\ell^2(G)$, given by $x\mapsto x\delta_e$. All $\Lambda$-conjugacy orbits outside $V$ are infinite by the preceding paragraph. For every finite $J\subset\Z$, let
\[
 O_J=\left\{\sum_{i\in J}v_i:\ v_i\in V_i\setminus\{0\}\right\},
\]
be the set of vectors in $V$ whose coordinate support equals $J$. In particular, $O_\varnothing=\{0\}$. By the Chinese remainder theorem and the transitivity of the individual quotient actions, the images of the finitely many nonzero coordinates can be prescribed independently. Thus each $O_J$ is a single $\Lambda$-orbit. Since each vector of $V$ belongs to exactly one such set, the $O_J$ are precisely the finite $\Lambda$-conjugacy orbits in $G$.

Set $e_i=\frac{1}{|V_i|}\sum_{v\in V_i}u_v$. These are $\Lambda$-invariant projections in the abelian algebra $L(V)$, so they commute. Since $\tau(u_v)=0$ for $v\ne0$ and $u_0=1$, we have $\tau(e_i)=|V_i|^{-1}=2^{-3n_i}$ by \eqref{eq:module-size}.

Since $u_{v+w}=u_vu_w$ for $v,w\in V$, we have
\begin{align*}
 z_J:=\sum_{v\in O_J}u_v
 &=\prod_{i\in J}\left(\sum_{v_i\in V_i\setminus\{0\}}u_{v_i}\right)\\
 &=\prod_{i\in J}(|V_i|e_i-1).
\end{align*}
We call $z_J$ the \emph{orbit sum} associated with $O_J$. In particular, $z_\varnothing=1$.

Set
\[
 p=\bigwedge_{i\in\Z}(1-e_i).
\]
Since the $e_i$ commute, $\bigvee_{i\in J}e_i\leq\sum_{i\in J}e_i$ for every finite $J\subset\Z$. By normality of the trace,
\[
 \tau(p)=1-\tau\Big(\bigvee_{i\in\Z}e_i\Big)
 \geq1-\sum_{i\in\Z}\tau(e_i)
 =1-\sum_{i\in\Z}\frac{1}{|V_i|}>\tfrac12,
\]
where the last inequality follows from \eqref{eq:small}. By invariance of the $e_i$, the projection $p$ is also invariant under $\Lambda$. Since $pe_i=0$ for every $i$, the product formula for $z_J$ gives $pz_J=(-1)^{|J|}p$.

The Fourier coefficients of a $\Lambda$-invariant vector in $\mathcal H$ are constant on each $\Lambda$-conjugacy orbit and vanish on infinite orbits by square summability. Hence the fixed-vector space $\mathcal H^\Lambda$ is the closed linear span of the $z_J$. Each orbit sum $z_J$ is invariant under conjugation by $\Lambda$, so $z_J\in N$. Together with $N\subseteq\mathcal H^\Lambda$, this gives
\[
 L^2(N,\tau)=\mathcal H^\Lambda.
\]
Since $pz_J=(-1)^{|J|}p$ and left multiplication by $p$ is continuous on $\mathcal H$, we have $p\mathcal H^\Lambda=\C p$. As $N\subseteq\mathcal H^\Lambda$ and $p\in N$, it follows that $pN=\C p$.

Suppose that $M$ has property Gamma, and let $(x_m)$ be a central sequence of trace-zero unitaries in $M$. Let $E_N:M\to N$ be the trace-preserving conditional expectation, whose extension to $\mathcal H$ is the orthogonal projection onto $\mathcal H^\Lambda$. Put $\eta_m=x_m-E_N(x_m)$. Then $\eta_m\in(\mathcal H^\Lambda)^\perp$, and for every $g\in\Lambda$,
\[
 \|\pi(g)\eta_m-\eta_m\|_2=\|[u_g,x_m]\|_2\longrightarrow0.
\]
By property (T) of $\Lambda$, the restriction of $\pi$ to $(\mathcal H^\Lambda)^\perp$ has a spectral gap. Thus $\|x_m-E_N(x_m)\|_2\to0$.
Since $E_N(x_m)\in N$ and $pN=\C p$, there exist scalars $\lambda_m\in\C$ such that $pE_N(x_m)=\lambda_mp$. Hence
\[
 \|px_m-\lambda_mp\|_2\leq\|x_m-E_N(x_m)\|_2\longrightarrow0.
\]
As $x_m$ is unitary, $\|px_m\|_2=\|p\|_2$, so $|\lambda_m|\to1$.
On the other hand, since $\tau(x_m)=0$, by the Cauchy--Schwarz inequality and the unitarity of $x_m$, we have
\begin{align*}
 |\tau(px_m)|&=|\tau((1-p)x_m)|\\
 &=|\tau((1-p)^2x_m)|\\
 &\leq\|1-p\|_2\|(1-p)x_m\|_2\\
 &=1-\tau(p).
\end{align*}
Since $\|px_m-\lambda_mp\|_2\to0$, we have $\tau(px_m)-\lambda_m\tau(p)\to0$. Together with $|\lambda_m|\to1$, this gives $\tau(p)\leq1-\tau(p)$, contradicting $\tau(p)>1/2$. This proves Theorem~\ref{thm:main}.

\section{Stability of the group}\label{sec:stability}
We prove Theorem~\ref{thm:stable} by constructing a stability
sequence. We use Kida's generalization
\cite[Theorem 1.4]{KidaCentral} of the Jones--Schmidt
stability criterion \cite{JS}, in the formulation of
Kerr and Tucker-Drob
\cite[Definition 4.2 and Theorem 4.3]{KerrTD}.
Specifically, for a pmp action $G\curvearrowright(X,\mu)$ on a standard probability space, it suffices to find measurable maps $c_m:X\to G$ such that $\theta_m(x)=c_m(x)\cdot x$ is a measure-preserving automorphism, and measurable sets $A_m\subseteq X$, with the following properties:
\begin{align}
 \mu\{x:c_m(g\cdot x)\ne gc_m(x)g^{-1}\}&\longrightarrow0 &&(g\in G),\label{eq:stab-equiv}\\
 \mu(\theta_m(D)\triangle D)&\longrightarrow0 &&(D\subseteq X\text{ measurable}),\label{eq:stab-sets}\\
 \mu(g\cdot A_m\triangle A_m)&\longrightarrow0 &&(g\in G),\label{eq:stab-ai}\\
 \mu(\theta_m(A_m)\triangle A_m)&\geq\tfrac12 &&(m\geq1).\label{eq:stab-nontrivial}
\end{align}
A sequence $(c_m,A_m)$ satisfying
\eqref{eq:stab-equiv}--\eqref{eq:stab-nontrivial}
is called a stability sequence for the action.
By the above criterion, the existence of such a
sequence implies that $G$ admits a free ergodic
stable pmp action. The auxiliary action need not
be free or ergodic.

\medskip\noindent\textbf{An auxiliary action.}
Put $K=\prod_{i\in\Z}V_i$, equipped with the product topology, where each $V_i$ carries the discrete topology. Then $K$ is a compact metrizable abelian group, and $V=\bigoplus_{i\in\Z}V_i$ is naturally a dense subgroup of $K$. Equip $K$ with its normalized Haar measure. The group $V$ acts on $K$ by translations, and $\Lambda$ acts coordinatewise by its given linear actions. The chosen bases identify $K$ with a product of copies of $\F_2$. The basis permutation defining $T$ extends to $K$ by permuting these scalar coordinates. Each scalar coordinate projection composed with the extension (or its inverse) is again a coordinate projection. Hence the extension is a continuous group automorphism and preserves normalized Haar measure by uniqueness. Let $s$ act by this extension.

By the universal property of the free product $B=\Lambda*\langle s\rangle$, these actions define an action of $B$ on $K$ by continuous group automorphisms, extending the given action of $B$ on $V$.

The semidirect product $G=V\rtimes B$ then acts affinely on $K$ by
\[
 (v,b)\cdot k=v+b\cdot k.
\]
Since translations and continuous group automorphisms of $K$ preserve its normalized Haar measure, this action is pmp.

To construct a stability sequence, we will use elements of $V$ to translate a coordinate of $K$ far out in the product, leaving the auxiliary probability-space coordinate unchanged, so that any fixed cylinder set is eventually unaffected. To witness the nontriviality of the translations, we need sets that inspect the very coordinates being translated. We therefore introduce an auxiliary space whose coordinates select an index $i$, a translation vector $v\in V_i$, and an $\F_2$-linear functional $f:V_i\to\F_2$ with $f(v)=1$. This last condition ensures that translation by $v$ interchanges the two fibers of $f$, namely $f^{-1}(0)$ and $f^{-1}(1)$. Transporting these triples coherently under the group action will give the required asymptotic equivariance and invariance.

To carry out this idea, for every positive packet index $m$, put
\[
 Y_m=\{(i,v,f):i\in I_m,\ v\in V_i,\ f\in V_i^*,\ f(v)=1\},
\]
where $V_i^*$ is the $\F_2$-linear dual. Equip each $Y_m$ with the discrete topology and the uniform probability measure $\nu_m$. Since the $V_i$, $i\in I_m$, have the same dimension over $\F_2$, the number of admissible pairs $(v,f)$ is independent of $i$. Thus
\begin{equation}\label{eq:uniform-index}
 \nu_m\{(i,v,f)\in Y_m:i=j\}=\frac1{\ell_m}\qquad(j\in I_m).
\end{equation}
Let $Y=\prod_{m\geq1}Y_m$, equipped with the product topology and product probability measure. Then $Y$ is a compact metrizable probability space. To define a pmp action of $B$ on $Y_m$, it suffices to give actions of $\Lambda$ and $\langle s\rangle$ by permutations of $Y_m$.

On each $Y_m$, let $\Lambda$ act by
\[
 g\cdot(i,v,f)=(i,g\cdot v,f\circ g^{-1})\qquad(g\in\Lambda).
\]
Here $g^{-1}$ in the third component denotes its linear action on $V_i$. For the action of $s$, we modify the shift $T$ at the terminal column of each packet so that it induces a cyclic transport within the packet.

Write $i_m^- =\min I_m$ and $i_m^+=\max I_m$. For $i\in I_m$, define its cyclic successor $i^+$ by
\[
 i^+=\begin{cases}i+1,& i<i_m^+,\\ i_m^-,& i=i_m^+.\end{cases}
\]
Let $S_i:V_i\to V_{i^+}$ be $T|_{V_i}$ if $i<i_m^+$, and the inverse of $T^{\ell_m-1}|_{V_{i_m^-}}$ if $i=i_m^+$. Define
\[
 s\cdot(i,v,f)=(i^+,S_i(v),f\circ S_i^{-1}).
\]
These maps are permutations of $Y_m$. By the free product property of $B$, they define a pmp action of $B$ on $Y$ by homeomorphisms, hence an action of $G$ through the quotient $G\to B$. In particular $V$ acts trivially on $Y$. Let $G$ act diagonally on $X=K\times Y$, with the product probability measure $\mu$.

\medskip\noindent\textbf{The stability sequence.}
For $x=(k,y)\in X$, write $k=(k_j)_{j\in\Z}$ and $y=(y_m)_{m\geq1}$. For each fixed $m\geq1$, write $y_m=(i,v,f)\in Y_m$. Identifying $V_i$ with its canonical image in $V$, define
\[
 c_m(x)=v\in V\subset G,\qquad q_m(x)=f(k_i)\in\F_2,
 \qquad A_m=q_m^{-1}(0).
\]
The transformation
\[
 \theta_m(x)=c_m(x)\cdot x=(k+v,y)
\]
is an involution since $v$ depends only on $y$ and $2v=0$. For each fixed $y$, translation by $v$ preserves Haar measure on $K$; hence by Fubini's theorem $\theta_m$ preserves $\mu$.

We establish three properties of these maps and sets.

\smallskip\noindent\emph{(i) Simultaneous equivariance and invariance.}
Consider the two identities
\begin{equation}\label{eq:simultaneous}
 c_m(g\cdot x)=gc_m(x)g^{-1},\qquad q_m(g\cdot x)=q_m(x).
\end{equation}
For $g\in\Lambda$, we have $(g\cdot y)_m=(i,g\cdot v,f\circ g^{-1})$ and $(g\cdot k)_i=g\cdot k_i$. Thus, by the semidirect product structure,
\begin{align*}
 c_m(g\cdot x)&=g\cdot v=gvg^{-1}=gc_m(x)g^{-1},\\
 q_m(g\cdot x)&=(f\circ g^{-1})(g\cdot k_i)=q_m(x).
\end{align*}

For a fixed $w\in V$, the first identity holds because $V$ is abelian and acts trivially on $Y$. The second also holds whenever the support of $w$ is disjoint from $I_m$, which is the case for all sufficiently large $m$.

For $g=s$, let
\[
 E_m=\{(k,y)\in X:y_m=(i,v,f),\ i=i_m^+\}.
\]
By \eqref{eq:uniform-index}, $\mu(E_m)=1/\ell_m$. For $x=(k,y)\notin E_m$, writing $y_m=(i,v,f)$,
we have
\[
 (s\cdot y)_m=s\cdot y_m
 =(i+1,S_i(v),f\circ S_i^{-1}),
\]
where $S_i=T|_{V_i}$. Moreover, $T$ maps the basis of $V_i$ bijectively onto the basis of $V_{i+1}$, so $(s\cdot k)_{i+1}=T(k_i)$. Hence
\begin{align*}
 c_m(s\cdot x)&=S_i(v)=T(v)=s\cdot v=sc_m(x)s^{-1},\\
 q_m(s\cdot x)&=(f\circ S_i^{-1})(T(k_i))=f(k_i)=q_m(x).
\end{align*}
Here the second line uses $S_i^{-1}(T(k_i))=k_i$. Thus both identities in \eqref{eq:simultaneous} hold outside $E_m$.

\smallskip\noindent\emph{(ii) Localization.}
The transformation $\theta_m$ leaves $y$ and all coordinates of $k$ outside $I_m$ unchanged. If a cylinder set $C\subseteq X$ depends only on finitely many $K$-coordinates indexed by $J\subseteq\Z$ and finitely many $Y$-coordinates, then $\theta_m(C)=C$ whenever $I_m\cap J=\varnothing$, hence for all sufficiently large $m$.

\smallskip\noindent\emph{(iii) Interchange of fibers.}
Since $f(v)=1$, we have
\[
 q_m(\theta_m(x))=f(k_i+v)=q_m(x)+1.
\]
As addition takes place in $\F_2$, and $\theta_m$ is an involution, this gives $\theta_m(A_m)=X\setminus A_m$.

\medskip\noindent\textbf{Verification of the stability criterion.}
For $g\in G$, let $\delta_m(g)$ be the measure of the set of points where at least one of the identities in \eqref{eq:simultaneous} fails. If both identities hold for $h$ at $x$ and for $g$ at $h\cdot x$, they hold for $gh$ at $x$. Moreover, the identities for $g$ at $x$ are equivalent to those for $g^{-1}$ at $g\cdot x$. By measure preservation,
\[
 \delta_m(gh)\leq\delta_m(g)+\delta_m(h),\qquad
 \delta_m(g^{-1})=\delta_m(g).
\]
By (i), $\delta_m(g)=0$ for $g\in\Lambda$, $\delta_m(w)=0$ for each fixed $w\in V$ and all sufficiently large $m$, and $\delta_m(s)\leq1/\ell_m\to0$. Since $V$, $\Lambda$, and $s$ generate $G$, it follows that $\delta_m(g)\to0$ for every $g\in G$. The left-hand side of \eqref{eq:stab-equiv} is at most $\delta_m(g)$; so is the left-hand side of \eqref{eq:stab-ai}, since
\[
 \mu(g\cdot A_m\triangle A_m)=\mu\{x:q_m(g\cdot x)\ne q_m(x)\}.
\]
This proves \eqref{eq:stab-equiv} and \eqref{eq:stab-ai} together.

For a measurable set $D\subseteq X$ and $\varepsilon>0$, choose a cylinder set $C$ with $\mu(D\triangle C)<\varepsilon$. By (ii) and measure preservation, for all sufficiently large $m$,
\[
 \mu(\theta_m(D)\triangle D)
 \leq 2\mu(D\triangle C)+\mu(\theta_m(C)\triangle C)<2\varepsilon.
\]
This proves \eqref{eq:stab-sets}. Finally, (iii) gives $\mu(\theta_m(A_m)\triangle A_m)=1$, proving \eqref{eq:stab-nontrivial}.

We have thus verified all four conditions \eqref{eq:stab-equiv}--\eqref{eq:stab-nontrivial}. By the Jones--Schmidt--Kida stability criterion, $G$ admits a free ergodic stable pmp action. This proves Theorem~\ref{thm:stable}.

\end{document}